\documentclass[11pt]{amsart}

\usepackage[T1]{fontenc}
\usepackage{lmodern}
\usepackage{amsmath,amssymb,amsthm}
\usepackage[margin=1in]{geometry}
\usepackage{enumitem}
\usepackage{microtype}
\usepackage{xcolor}
\usepackage{tikz}
\usepackage[colorlinks=true,linkcolor=blue!50!black,citecolor=blue!50!black,urlcolor=blue!50!black]{hyperref}

\theoremstyle{plain}
\newtheorem{theorem}{Theorem}[section]
\newtheorem{lemma}[theorem]{Lemma}
\newtheorem{corollary}[theorem]{Corollary}
\newtheorem{claim}[theorem]{Claim}

\theoremstyle{definition}
\newtheorem{definition}[theorem]{Definition}
\newtheorem{question}[theorem]{Question}

\numberwithin{equation}{section}

\newcommand{\cA}{\mathcal{A}}
\newcommand{\cB}{\mathcal{B}}
\newcommand{\cM}{\mathcal{M}}
\newcommand{\cO}{\mathcal{O}}
\newcommand{\cT}{\mathcal{T}}
\newcommand{\cV}{\mathcal{V}}
\newcommand{\cX}{\mathcal{X}}
\newcommand{\bb}{\mathbf{b}}

\hypersetup{pdftitle={Prescribing color class sizes under an Ore-type degree condition},
            pdfauthor={Jaehoon Kim and Zimu Xiang}}
\title[Prescribing color class sizes]{Prescribing color class sizes\\under an Ore-type degree condition}

\author{Jaehoon Kim}
\address{Department of Mathematical Sciences, KAIST, South Korea}
\email{jaehoon.kim@kaist.ac.kr}
\author{Zimu Xiang}
\address{Shanghai Center for Mathematical Sciences, Fudan University, Shanghai 200438, China}
\email{zimuxiang@fudan.edu.cn}
\thanks{J.~Kim was supported by the National Research Foundation of Korea (NRF) grant funded by the Korea government (MSIT) No.~RS-2023-00210430.}

\date{}

\begin{document}

\begin{abstract}
We determine which lists of color class sizes can be prescribed for every $n$-vertex graph in which the degrees of the ends of each edge sum to at most $2k-1$.
For $n=ks+m$ with $0\leq m<k$, these are the lists of positive integers with sum $n$ in which each entry is at most $s+1$ and at most $m$ entries equal $s+1$.
Equivalently, a disjoint union of cliques on $n$ vertices packs with every such graph if and only if its cliques satisfy the same two restrictions.
Both restrictions are necessary, since the class sizes of every proper coloring of the disjoint union $sK_k\sqcup K_m$ satisfy them. The star $K_{1,2k-1}$ shows that the bound $2k-1$ is sharp.
The result proves a conjecture of Birken on graphs of maximum degree at most $k-1$ and extends the Ore-type theorem of Kierstead and Kostochka on equitable coloring.
\end{abstract}

\maketitle

\section{Introduction}\label{sec:intro}

When $n=ks+m$ with $0\leq m<k$ and $n\geq k$, an equitable $k$-coloring of an $n$-vertex graph partitions its vertices into $m$ independent sets of size $s+1$ and $k-m$ of size $s$.
The Hajnal--Szemer\'edi theorem~\cite{HS1970} guarantees such a coloring for graphs of maximum degree at most $k-1$.
Kierstead and Kostochka~\cite{KK2008ore} proved that it suffices for the degrees at the ends of each edge to sum to at most $2k-1$.

Which other lists of sizes can we prescribe for graphs of maximum degree at most $k-1$?
For a list $\bb$ of positive integers with sum $n$, a \emph{$\bb$-coloring} of an $n$-vertex graph $G$ is a partition of its vertex set $V(G)$ into independent sets whose sizes are the entries of $\bb$.
The number of classes may exceed $k$.
In their work on sampling colorings, Kuchukova, Perkins and Povill~\cite{KPP2026} conjectured that every $n$-vertex graph $G$ whose maximum degree $\Delta(G)$ is at most $k-1$ has a $\bb$-coloring for every list $\bb$ with entries at most $\lfloor n/k\rfloor$.
Birken~\cite{Birken2026} proved this by adapting the short proof of the Hajnal--Szemer\'edi theorem due to Kierstead and Kostochka~\cite{KK2008short}.

To see how many larger classes one might allow, consider the disjoint union $sK_k\sqcup K_m$ of $s$ cliques of order $k$ and a clique of order $m$, omitting the last clique if $m=0$.
This graph has maximum degree at most $k-1$. An independent set takes at most one vertex from each clique, so it has size at most $s+1$. Each independent set of size $s+1$ uses one of the $m$ vertices outside the $s$ copies of $K_k$, so at most $m$ classes can have that size.
Birken~\cite{Birken2026} noted this example and conjectured that for $m>0$ these restrictions suffice for every graph $G$ with $\Delta(G)\leq k-1$.
We prove this under the weaker condition of Kierstead and Kostochka.
The \emph{Ore-degree} of a graph $G$ is $\theta(G)=\max_{xy\in E(G)}(d(x)+d(y))$, where $E(G)$ is the edge set of $G$ and $d(v)$ is the degree of a vertex $v$ in $G$, with $\theta(G)=-\infty$ if $G$ has no edges.

\begin{theorem}\label{thm:main}
Let $k\geq1$ be an integer, and let $G$ be a graph on $n\geq1$ vertices with $\theta(G)\leq2k-1$.
Write $n=ks+m$ with $0\leq m<k$.
Then $G$ has a $\bb$-coloring for every list $\bb$ of positive integers with sum $n$ in which every entry is at most $s+1$ and at most $m$ entries equal $s+1$.
\end{theorem}

By Theorem~\ref{thm:main}, every $n$-vertex graph $G$ with $\theta(G)\leq2k-1$ has a $\bb$-coloring for every list $\bb$ for which $sK_k\sqcup K_m$ has one. In this sense, $sK_k\sqcup K_m$ is the worst case.

Since $\theta(G)\leq2\Delta(G)$, Theorem~\ref{thm:main} implies Birken's conjecture.

\begin{corollary}[Birken's conjecture]\label{cor:birken}
Let $G$ have $n=ks+m$ vertices, where $1\leq m<k$.
If $\Delta(G)\leq k-1$, then $G$ has a $\bb$-coloring for every list $\bb$ as in Theorem~\ref{thm:main}.
\end{corollary}

When $n\geq k$, a list of length $k$ satisfying the two restrictions consists of the sizes of an equitable $k$-coloring, up to order. For this list, our argument proves the theorem of Kierstead and Kostochka~\cite{KK2008ore} without invoking it. For $n<k$, the equitable coloring is immediate.
The bound $2k-1$ is sharp even for equitable $k$-colorings. The star $K_{1,2k-1}$ has degree sum $2k$ on every edge and its center lies in no independent pair, so its vertices cannot be partitioned into $k$ pairs~\cite{KK2008ore}.

The restriction on the number of classes of size $s+1$ is needed even for regular graphs that are not disjoint unions of cliques.
For even $k\geq4$ and $s\geq2$, the $(k-1)$-regular graph $(s-1)K_k\sqcup K_{k-1,k-1}$ has $ks+k-2$ vertices, so $m=k-2$. It has no $\bb$-coloring for the list with $k-1$ entries $s+1$ and one entry $s-1$.
Each of the $k-1$ larger classes needs at least two vertices from the bipartite component, all on one side. As this component has $2(k-1)$ vertices, each of these classes takes exactly two. These pairs would then partition each side, which is impossible as $k-1$ is odd.

From Theorem~\ref{thm:main}, we obtain a sufficient condition in terms of the largest entry alone.

\begin{corollary}\label{cor:uniform}
Let $k\geq1$, and let $G$ be a graph on $n\geq1$ vertices with $\theta(G)\leq2k-1$.
Then $G$ has a $\bb$-coloring for every list $\bb$ of positive integers with sum $n$ in which every entry is at most $\lfloor(n+1)/k\rfloor$.
\end{corollary}

When $m=k-1$, the bound is $s+1$, and at most $m$ entries have this size since $k$ of them would have sum greater than $n$. For $m\leq k-2$, the bound is $s$.
For $\Delta(G)\leq k-1$, this improves the bound $\lfloor n/k\rfloor$ of Birken~\cite{Birken2026} by one when $k$ divides $n+1$.
For $n\geq k\geq2$, the graph $sK_k\sqcup K_m$ shows that the bound of Corollary~\ref{cor:uniform} is sharp. It has no $\bb$-coloring for the list with one entry $s+2$ if $m=k-1$, or with $m+1$ entries $s+1$ if $m\leq k-2$, where the other entries are ones.
For $1\leq m\leq k-2$, Kuchukova, Perkins and Povill~\cite{KPP2026} gave this example with $m$ isolated vertices in place of $K_m$.

Two graphs of the same order \emph{pack} if a bijection of their vertex sets maps each edge of one to a nonedge of the other.
Prescribing class sizes is equivalent to packing with a disjoint union of cliques, where we count an isolated vertex as a clique of order one.
Indeed, such a bijection maps the cliques onto independent sets of the prescribed sizes, and any partition into such sets yields a packing.
Hence Theorem~\ref{thm:main} and the example $sK_k\sqcup K_m$ imply the following characterization.

\begin{corollary}\label{cor:packing}
Let $F$ be a disjoint union of cliques on $n=ks+m\geq1$ vertices, where $k\geq1$ and $0\leq m<k$.
Then $F$ packs with every $n$-vertex graph $G$ satisfying $\theta(G)\leq2k-1$ if and only if all components of $F$ have order at most $s+1$ and at most $m$ of them have order $s+1$.
The same characterization holds for the family of graphs with $\Delta(G)\leq k-1$.
\end{corollary}

Bollob\'as and Eldridge~\cite{BE1978} and Catlin~\cite{Catlin1976} conjectured that two $n$-vertex graphs $G$ and $F$ pack if $(\Delta(G)+1)(\Delta(F)+1)\leq n+1$.
Kim and Liu~\cite{KL2026} proved this conjecture asymptotically, and exactly for all sufficiently large $n$ when one of the two graphs has bounded maximum degree. Lin and Yang~\cite{LY2026} independently proved the case of bounded maximum degree.
For $\Delta(G)=k-1$ and a disjoint union $F$ of cliques with largest order $s+1$, the inequality of Bollob\'as, Eldridge and Catlin requires $m=k-1$, whereas Corollary~\ref{cor:packing} allows every $m\geq1$, provided that at most $m$ cliques have order $s+1$.
For example, with $k=8$ and $28=8\cdot3+4$, Corollary~\ref{cor:packing} shows that every $28$-vertex graph of maximum degree at most seven packs with $4K_4\sqcup6K_2$, although $(7+1)(3+1)=32>29$.

Kostochka and Yu~\cite{KY2007} conjectured the same packing conclusion with $\theta(G)/2$ in place of $\Delta(G)$. Kim and Liu~\cite{KL2026} also proved it for all sufficiently large $n$ when $\theta(G)$ is bounded. Csaba and Nagy-Gy\"orgy~\cite{CNG2019} proposed the bound with $\lfloor\theta(G)/2\rfloor$ in place of $\theta(G)/2$.
When $F$ is a disjoint union of cliques, Corollary~\ref{cor:uniform} implies all three conjectures. Indeed, if $G$ has an edge, take $k=\lfloor\theta(G)/2\rfloor+1$. Then $\theta(G)\leq2k-1$. Since $k\leq\theta(G)/2+1\leq\Delta(G)+1$, each of the three hypotheses implies $k(\Delta(F)+1)\leq n+1$.
Each clique of $F$ therefore has order at most $\lfloor(n+1)/k\rfloor$. An edgeless $G$ packs with every $F$.

One might hope to deduce Theorem~\ref{thm:main} from the theorem of Kierstead and Kostochka by splitting the classes of an equitable coloring.
This works whenever the entries of $\bb$ can be partitioned into $k$ groups, each with sum $s$ or $s+1$.
However, even repeated applications of the equitable coloring theorem need not suffice.
For example, let $k=2$, $n=18$ and $\bb=(8,6,4)$.
Suppose that at each step we equitably color the remaining graph with at least $k$ colors and take one or more sets of the prescribed sizes, each contained in a color class.
An equitable $2$-coloring has two classes of size nine, each accommodating at most one prescribed set, while an equitable coloring with more colors has no class of size at least eight.
Thus at least one entry remains after the first step.
At every subsequent step, the remaining list consists of one or two distinct even integers with sum $N$.
The largest remaining entry exceeds $N/2$, whereas every class of an equitable coloring with at least two colors has size at most $N/2$.
Hence this procedure cannot finish.

All graphs are finite and simple. For a vertex $v$ and a vertex set $X$, we write $N_X(v)$ for the set of neighbors of $v$ in $X$ and $d_X(v)=|N_X(v)|$.
We abbreviate $X\cup\{v\}$ and $X\setminus\{v\}$ to $X+v$ and $X-v$. For disjoint vertex sets $X,Y$, we write $e(X,Y)$ for the number of edges of $G$ between them. The independence number of a graph $F$ is denoted by $\alpha(F)$.

We organize the rest of the paper as follows.
In Section~\ref{sec:outline}, we outline the inductive proof, which we give in Sections~\ref{sec:setup}--\ref{sec:lastcase}.
In Section~\ref{sec:question}, we consider graphs of Ore-degree at most $2k$ and a question for connected graphs.

\section{Proof outline}\label{sec:outline}

Suppose that $G$ has no $\bb$-coloring. Starting from a coloring with one vertex uncolored, we adapt the argument of Kierstead and Kostochka~\cite{KK2008ore} to find a class of size $s+1$ and use its vertices and their neighbors to complete the coloring by induction.

We prove the following form of Theorem~\ref{thm:main}.

\begin{theorem}\label{thm:general}
Let $k,s$ be integers and let $G$ be an $n$-vertex graph with $\theta(G)\leq2k-1$.
Let $\bb$ be a list of positive integers with sum $n$, each at most $s+1$, such that at most $n-ks$ entries equal $s+1$.
Then $G$ has a $\bb$-coloring.
\end{theorem}

For $k\geq1$, taking $s=\lfloor n/k\rfloor$ yields $n-ks=m$ and hence Theorem~\ref{thm:main}.
In Theorem~\ref{thm:general}, $s$ need not be $\lfloor n/k\rfloor$, so the induction can change $n$, $k$ and $s$ independently. With $s$ fixed, the bound $n-ks$ on the number of entries equal to $s+1$ drops by one when we delete a vertex and keep $k$, and rises by $s$ when we lower $k$ by one and keep $n$. We can also lower $s$ when the sizes still to be prescribed are smaller.

Kierstead and Kostochka~\cite{KK2008ore} delete an edge of a minimal counterexample and start from a coloring with one class too large and one too small.
We instead split the smallest prescribed size $b_0$ greater than one into two parts of sizes $b_0-1$ and $1$.
Induction on the number of vertices minus the number of entries gives a coloring for the longer list.
Uncoloring the new singleton leaves one class $R$ short of a vertex.
We call such a coloring a \emph{near $\bb$-coloring}.

Draw an arc from $X$ to $Y$ if a vertex of $X$ has no neighbor in $Y$ and can therefore move to $Y$.
A class is \emph{accessible} if it has a path to $R$, possibly of length zero.
We call the other classes \emph{inaccessible}.
Moving a vertex along each arc of a path of positive length ending at $R$ fills $R$ and makes room in its first class.
Let $A$ be the union of the $a$ accessible classes, and let $B$ consist of the remaining vertices, including the uncolored vertex.
Every vertex of $B$ has a neighbor in each accessible class, as otherwise its own class would be accessible or, for the uncolored vertex, we could complete the coloring along a path.
Consequently $\theta(G[B])\leq 2q-1$, where $q=k-a$, and for any $y\in B$ we can recolor $B-y$ with the sizes of the inaccessible classes by induction (Lemma~\ref{lem:setup}).

If $z$ is the only neighbor of a vertex $y\in B$ in an accessible class $X$, we can switch $z$ and $y$: we replace $X$ by $X-z+y$, recolor $B-y$, and leave $z$ uncolored.
The result is again a near $\bb$-coloring, since any vertex may be the uncolored one.
In Lemma~7 of~\cite{KK2008ore}, $z$ must receive a color, so this step is simpler here.

Call an accessible class \emph{terminal} if all other accessible classes can reach $R$ without it.
After a switch at a terminal class $X$, all accessible classes remain accessible, with $X-z+y$ in place of $X$ (see the proof of Lemma~\ref{lem:exchange}).
We choose a near $\bb$-coloring that maximizes $a$ and then minimizes the number of edges between $A$ and $B$.
For a vertex $z$ in a terminal class $X$, the set $S_z$ of vertices of $B$ whose only neighbor in $X$ is $z$ forms a clique.
Otherwise, for nonadjacent $y,y'\in S_z$, the switch of $z$ and $y$ makes the class of $y'$ accessible, contradicting the maximality of $a$ (Figure~\ref{fig:switch}).
The minimality of the number of edges between $A$ and $B$, together with $d(z)+d(y)\leq 2k-1$ for $y\in S_z$, gives $|S_z|\leq q$ (Lemma~\ref{lem:exchange} and~\eqref{eq:dB}).

We use this single coloring throughout, simplifying the two cases of Claim~10 in~\cite{KK2008ore}.
For a suitable family of $t$ terminal classes (Lemma~\ref{lem:select}), each vertex of $B$ sends at least $2t$ units of charge to their vertices, and each vertex receives at most $2q$ units.
Since $|B|>qs$, more than $ts$ vertices receive charge.
So some terminal class $W$ has $s+1$ vertices, all receiving charge, which would be impossible if all sizes were at most $s$.
Counting their neighbors in $B$ also bounds the sum of $q-|S_z|$ over $z\in W$ with $S_z\neq\emptyset$ (Lemma~\ref{lem:terminal}).

We complete the coloring by a new argument that uses $W$ and its neighbors in $B$ (Sections~\ref{sec:completion} and~\ref{sec:lastcase}).
Moving a vertex $x$ of $W$ along the first arc of a path to $R$ and continuing along the path leaves $B\cup(W-x)$ to be colored with the colors of $W$ and the inaccessible classes.
We fill as much of $W-x$ as possible with whole color classes from the inaccessible classes.
If this fills $W-x$, we color $B$ by induction.
Otherwise $h$ vertices of $W-x$ remain, and we are still free to choose which ones.

The difficulty is the bound $|B|-qs$ on the number of colors of size $s+1$, including the color of $W$.
Sharing a smaller color between the $h$ vertices and $\ell$ vertices of $B$ would lower this bound by $\ell$ without reducing the number of large colors we need.

In Case~1, at least $h$ vertices $z$ of $W-x$ have $|S_z|=q$.
We use the same $q+1$ colors, including every color of size $s+1$, on $h$ of the cliques $S_z+z$ (Figure~\ref{fig:placing}).
Outside them, each of these colors needs $h$ fewer vertices, so we can replace $s$ by $s-h$.
Each clique has at most one edge to the rest of $B\cup(W-x)$, so we can permute its colors.
If there are too few such cliques, we share a color as above.

Let $B_0$ consist of the vertices of $B$ with exactly one neighbor in each accessible class.
In Case~2, $G[B_0]$ has no independent set of size $\ell+1$, and we choose the $\ell$ vertices so that every other vertex of $B_0$ has a neighbor among them.
Then every remaining vertex of $B$ has at least $a+1$ neighbors outside the rest of $B$, so we can replace $q$ by $q-1$, gaining $s\geq\ell$ in the bound $|B|-qs$.

In Case~3, an independent set of size $\ell+1$ in $B_0$ gives a distinct terminal class $L$ for each color of size $s+1$ (Claim~\ref{cl:terminal}).
We place each such color in $B$ so that every remaining vertex of $B$ with exactly one neighbor in $L$ has a neighbor of this color, which lowers $q$ by one (Figure~\ref{fig:case3}).
We then choose the $\ell$ vertices and finish with $s-h$ in place of $s$.

\section{Recoloring with one uncolored vertex}\label{sec:setup}

In the induction step, we first leave one vertex uncolored. We show that the vertices outside the accessible classes, with any one of them omitted, can be colored with the sizes of the inaccessible classes. By changing which vertex is uncolored, we then show that each set $S_z$ with $z$ in a terminal class is a clique.

Fix $k$, $s$, $G$ and $\bb$ as in Theorem~\ref{thm:general}.
If $k\leq1$, then $G$ has no edges, since $\theta(G)\leq2k-1\leq1$. Hence any partition with the prescribed sizes is a $\bb$-coloring.
Note that we allow $k\leq0$, since in the induction below we apply Theorem~\ref{thm:general} with smaller values of $k$, which need not be positive.
For $k\geq2$, we induct on $k$ and, for fixed $k$, on $n$ minus the number of entries of $\bb$.

We obtain the smaller values of $k$ by counting neighbors outside an induced subgraph.
If every vertex of $X\subseteq V(G)$ has at least $r\geq1$ neighbors outside $X$, then
\begin{equation}\label{eq:drop}
   \theta(G[X])\leq 2(k-r)-1 .
\end{equation}
Indeed, $d_X(x)+d_X(y)\leq d(x)+d(y)-2r\leq2(k-r)-1$ for every $xy\in E(G[X])$.
Since $k-r<k$, it remains only to check the other hypotheses of Theorem~\ref{thm:general} whenever we apply it to $G[X]$ with parameter $k-r$.

\subsection{Near \texorpdfstring{$\bb$}{b}-colorings and the digraph \texorpdfstring{$H$}{H}}

Suppose that $G$ has no $\bb$-coloring. Some entry of $\bb$ is larger than one, since singleton classes always give a proper coloring. In particular, $s\geq1$, as every entry is at most $s+1$.
Let $b_0$ be the smallest entry larger than one.
We replace one occurrence of $b_0$ by $b_0-1$ and $1$.
The sum does not change, the number of entries increases, and the number of entries equal to $s+1$ does not increase, since $b_0-1\leq s$ and $1\leq s$.
By induction on $n$ minus the number of entries, there is a coloring with the resulting sizes. We uncolor the vertex of the new singleton class and discard that class.
All but one class now have their prescribed sizes. The remaining class $R$ has prescribed size $b_0$ and contains $b_0-1$ vertices.

\begin{definition}\label{def:near}
Let $\cV$ be a family of disjoint independent sets of $G$, with a prescribed size $b(X)$ for each $X\in\cV$, such that these prescribed sizes are the entries of $\bb$.
We call $\cV$ a \emph{near $\bb$-coloring} of $G$ if one member $R$ of $\cV$ has $b(R)=b_0$ and $|R|=b_0-1$, and every member $X\neq R$ has $|X|=b(X)$.
The members of $\cV$ are called \emph{classes}.
\end{definition}

The coloring obtained in this way is a near $\bb$-coloring. In every such coloring, exactly one vertex lies in no class. We call it the \emph{uncolored vertex}.

For a near $\bb$-coloring $\cV$, we consider the digraph $H$ of Kierstead and Kostochka~\cite{KK2008short,KK2008ore}, also used by Birken~\cite{Birken2026}. Its vertices are the classes. For distinct classes $X,Y$, there is an arc $XY$ if some vertex in $X$ has no neighbor in $Y$. Such a vertex is \emph{movable} to $Y$.
If we can add a vertex to the first class of a path ending at $R$, then we can fill $R$ by moving one vertex along each arc of the path. We will also apply the following lemma to a path with its first class removed, adding a vertex of that class that is movable to the next class.

\begin{lemma}\label{lem:shift}
Let $X_1\dots X_j$ be a path in $H$, where $j\geq1$, and let $v$ be a vertex outside $X_1\cup\dots\cup X_j$ with no neighbor in $X_1$.
Then $(X_1\cup\dots\cup X_j)+v$ has a partition into independent sets $X'_1,\dots,X'_j$ with $|X'_i|=|X_i|$ for $i<j$ and $|X'_j|=|X_j|+1$.
\end{lemma}

\begin{proof}
Let $x_0=v$, and for $1\leq i<j$ choose $x_i\in X_i$ movable to $X_{i+1}$.
Let $X'_i=X_i-x_i+x_{i-1}$ for $i<j$ and $X'_j=X_j+x_{j-1}$.
Each $X'_i$ is independent, since $x_{i-1}$ has no neighbor in $X_i$.
\end{proof}

A class is called \emph{accessible} if it has a path to $R$, with the path of length zero allowed for $R$, and \emph{inaccessible} otherwise.
Let $\cA$ be the family of accessible classes and $\cB$ the family of inaccessible classes, and set $a=|\cA|$ and $q=k-a$.
Write $A=\bigcup_{X\in\cA}X$ and $B=V(G)\setminus A$, so $B$ includes the uncolored vertex.
For a family $\cX$ of classes, let $\bb_{\cX}$ be the list of the prescribed sizes of the classes in $\cX$.
Let $c$ be the number of inaccessible classes of prescribed size $s+1$. 
For $y\in B$, to color $G[B-y]$ with the sizes of the inaccessible classes by induction with parameter $q$, we need $c\leq|B|-1-qs$.
We set $\sigma=(|B|-1-qs)-c$, so that
\[
  |B|=qs+c+1+\sigma.
\]
Note that $q$ need not be the number of inaccessible classes, since $\bb$ may have more than $k$ entries.

The next lemma shows that we can recolor $B-y$ for every $y\in B$, and hence that $G[A+y]$ has no $\bb_{\cA}$-coloring. Parts~\ref{setup:meet} and~\ref{setup:recolor} correspond to (1) and (2) of~\cite{KK2008ore}, and part~\ref{setup:theta} to the inequality between them.

\begin{lemma}\label{lem:setup}
Every near $\bb$-coloring of $G$ has the following properties.
\begin{enumerate}[label=\upshape(\roman*)]
\item\label{setup:meet} Every vertex of $B$ has a neighbor in every accessible class.
\item\label{setup:size} $\sigma\geq\sum_{X\in\cA,\,b(X)\leq s}(s-b(X))\geq0$.
\item\label{setup:theta} $\theta(G[B])\leq2q-1$.
\item\label{setup:recolor} For every $y\in B$, the graph $G[B-y]$ has a $\bb_{\cB}$-coloring.
\item\label{setup:noA} For every $y\in B$, the graph $G[A+y]$ has no $\bb_{\cA}$-coloring.
\end{enumerate}
\end{lemma}

\begin{proof}
Suppose that $y\in B$ has no neighbor in an accessible class $X$.
If $y$ lies in a class $Y$, then $YX$ is an arc of $H$, so $Y$ is accessible, contrary to $y\in B$.
Hence $y$ is the uncolored vertex. We apply Lemma~\ref{lem:shift} with $v=y$ to a path from $X$ to $R$ and keep the other classes.
This yields a $\bb$-coloring of $G$, which proves~\ref{setup:meet}.

To prove~\ref{setup:size}, we sum $\min\{b(X),s\}$ over all classes. This sum is $n$ minus the number of entries equal to $s+1$, so it is at least $ks$.
The inaccessible classes have total size $|B|-1$, and $c$ of them have size $s+1$, so they contribute $|B|-1-c=qs+\sigma$.
The $a$ accessible classes contribute $sa$ minus the sum in~\ref{setup:size}.
Since $q+a=k$, this implies~\ref{setup:size}.

Since $R$ is accessible, $a\geq1$, so~\ref{setup:theta} follows from~\ref{setup:meet} and~\eqref{eq:drop}.
For $y\in B$, the same bound holds for $G[B-y]$. The entries of $\bb_{\cB}$ sum to $|B|-1$ and are at most $s+1$. Exactly $c$ of them equal $s+1$, and $c=|B|-1-qs-\sigma\leq|B|-1-qs$ by~\ref{setup:size}.
Now~\ref{setup:recolor} follows by induction with parameter $q$. Combining such a coloring with a $\bb_{\cA}$-coloring of $G[A+y]$ would yield a $\bb$-coloring of $G$, which proves~\ref{setup:noA}.
\end{proof}

\subsection{Switches at an accessible class}

We choose a near $\bb$-coloring $\cV$ for which $a$ is as large as possible, and subject to this $e(A,B)$ is as small as possible.
For the rest of the proof of Theorem~\ref{thm:general}, we take all notation for near $\bb$-colorings with respect to this coloring $\cV$ unless another coloring is specified.

Let $B_0$ consist of the vertices of $B$ with exactly one neighbor in each accessible class.
For $z$ in an accessible class $X$, let $S_z$ be the set of vertices of $B$ whose only neighbor in $X$ is $z$.
To switch $z$ and a vertex $y\in S_z$, we replace $X$ by $X-z+y$, recolor $B-y$ by Lemma~\ref{lem:setup}\ref{setup:recolor} and leave $z$ uncolored. The next lemma, the counterpart of Lemma~6 of~\cite{KK2008ore}, shows that if $S_z\neq\emptyset$, then $z$ cannot move along the first arc of any path from its class to $R$, so these arcs remain arcs after a switch at $z$.

\begin{lemma}\label{lem:movable}
Let $P$ be a path in $H$ from $X\ne R$ to $R$. If $x\in X$ is movable to the second class of $P$, then $S_x=\emptyset$.
\end{lemma}

\begin{proof}
Suppose that $y\in S_x$. We apply Lemma~\ref{lem:shift} with $v=x$ to $P$ without its first class $X$, and replace $X$ by $X-x+y$, which is independent since $x$ is the only neighbor of $y$ in $X$.
With the other accessible classes, this yields a $\bb_{\cA}$-coloring of $G[A+y]$, contrary to Lemma~\ref{lem:setup}\ref{setup:noA}.
\end{proof}

An accessible class $X$ is called \emph{terminal} if every accessible class other than $X$ has a path to $R$ avoiding $X$.
Note that $R$ is terminal if and only if $a=1$.
For a terminal class, the following lemma corresponds to Lemma~7 of~\cite{KK2008ore}. It also allows $X=R$ with $y\in B_0$, as then the last arcs of the paths into $R$ remain arcs after the switch.
We will use the case $X=R$ in Section~\ref{sec:lastcase} to show that distinct vertices of an independent set in $B_0$ have distinct neighbors in $R$.

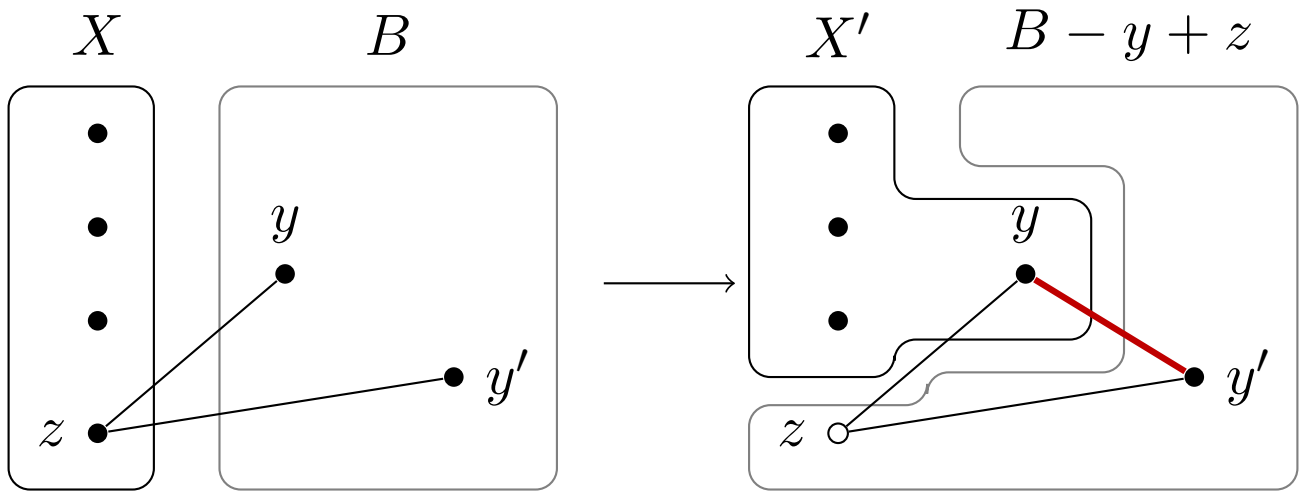
\begin{figure}[t]
\centering
\begin{tikzpicture}[scale=0.62,
  v/.style={circle,fill=black,inner sep=1.3pt},
  u/.style={circle,draw=black,fill=white,inner sep=1.3pt}]
\begin{scope}
\draw[rounded corners] (-0.95,-0.6) rectangle (0.6,3.7);
\node at (0,4.25) {$X$};
\draw[black!50,rounded corners] (1.3,-0.6) rectangle (4.9,3.7);
\node at (3.1,4.25) {$B$};
\foreach \t in {1.2,2.2,3.2} \node[v] at (0,\t) {};
\node[v,label=left:{$z$}] (z) at (0,0) {};
\node[v,label=above:{$y$}] (y) at (2,1.7) {};
\node[v,label=right:{$y'$}] (y2) at (3.8,0.6) {};
\draw (z) -- (y);
\draw (z) -- (y2);
\end{scope}
\draw[->] (5.4,1.6) -- (6.8,1.6);
\begin{scope}[shift={(7.9,0)}]
\draw[rounded corners] (-0.95,0.6) -- (-0.95,3.7) -- (0.6,3.7) -- (0.6,2.5) -- (2.7,2.5) -- (2.7,1.0) -- (0.6,1.0) -- (0.6,0.6) -- cycle;
\node at (0,4.25) {$X'$};
\draw[black!50,rounded corners] (-0.95,-0.6) -- (4.9,-0.6) -- (4.9,3.7) -- (1.3,3.7) -- (1.3,2.85) -- (3.05,2.85) -- (3.05,0.65) -- (0.95,0.65) -- (0.95,0.3) -- (-0.95,0.3) -- cycle;
\node at (3.1,4.25) {$B-y+z$};
\foreach \t in {1.2,2.2,3.2} \node[v] at (0,\t) {};
\node[u,label=left:{$z$}] (z) at (0,0) {};
\node[v,label=above:{$y$}] (y) at (2,1.7) {};
\node[v,label=right:{$y'$}] (y2) at (3.8,0.6) {};
\draw (z) -- (y);
\draw (z) -- (y2);
\draw[red!75!black,very thick] (y) -- (y2);
\end{scope}
\end{tikzpicture}
\caption{Switch at a terminal class $X\neq R$. Only some vertices and edges are shown. Before the switch (left), $z$ is the only neighbor in $X$ of each of $y$ and $y'$. After the switch (right), $z$ is uncolored, $y'$ lies in $B-y+z$, and $X'=X-z+y$ is still accessible, so $y'$ has a neighbor in $X'$. Since it has none in $X-z$, it is adjacent to $y$ (red edge).}
\label{fig:switch}
\end{figure}

\begin{lemma}\label{lem:exchange}
Let $z$ belong to an accessible class $X$ and let $y\in S_z$. Suppose that $X$ is terminal, or that $X=R$ and $y\in B_0$. Then
\begin{enumerate}[label=\upshape(\roman*)]
\item\label{exch:cut} $d_B(z)+d_A(y)\leq k$, and
\item\label{exch:clique} $y$ is adjacent to every vertex of $S_z-y$.
\end{enumerate}
\end{lemma}

\begin{proof}
We switch $z$ and $y$ and compare the new coloring with $\cV$, using the maximality of $a$ for~\ref{exch:clique} and the minimality of $e(A,B)$ for~\ref{exch:cut}.
The set $X'=X-z+y$ is independent because $z$ was the only neighbor of $y$ in $X$, so we obtain another near $\bb$-coloring with the same prescribed sizes.

We check that its accessible classes include all those from $\cA$, with $X'$ in place of $X$.
\begin{itemize}
\item If $X$ is terminal, every class in $\cA\setminus\{X\}$ has an unchanged path to $R$ avoiding $X$. If $X\neq R$, a path from $X$ to $R$ is still a path with $X'$ in place of $X$. Indeed, by Lemma~\ref{lem:movable} a vertex $w\in X$ movable to the second class of the path has $S_w=\emptyset$. Hence $w\neq z$, as $y\in S_z$, and $w$ still lies in $X'$.
\item If $X=R$ and $y\in B_0$, then on a path ending at $R$ only the last arc needs checking.
Let this arc be $YR$, and let $w\in Y$ be movable to $R$. By Lemma~\ref{lem:movable}, $S_w=\emptyset$.
The unique neighbor of $y$ in $Y$ is therefore different from $w$, so $w$ is movable to $R-z+y$.
\end{itemize}
In either case the class of the new coloring that is one vertex short, $R$ or $R-z+y$, is accessible.

By maximality of $a$ these are all the accessible classes of the new coloring. Their union is $A-z+y$ and its complement is $B-y+z$.
Let $y'\in S_z-y$. By Lemma~\ref{lem:setup}\ref{setup:meet} applied to the new coloring, $y'$ has a neighbor in $X'$.
Since $z$ is the only neighbor of $y'$ in $X$, this neighbor is $y$, which proves~\ref{exch:clique} (Figure~\ref{fig:switch}).

Finally we compare $e(A,B)$ with $e(A-z+y,B-y+z)$. Only $z$ and $y$ change sides, and the edge $zy$ is counted in both numbers.
The other edges incident with $z$ or $y$ contribute $d_B(z)+d_A(y)-2$ to $e(A,B)$ and $d_A(z)+d_B(y)$ to $e(A-z+y,B-y+z)$.
By the choice of $\cV$, $e(A,B)$ is minimum among the near $\bb$-colorings with $a$ accessible classes, so $d_B(z)+d_A(y)-2\leq d_A(z)+d_B(y)$.
Adding $d_B(z)+d_A(y)$ to both sides gives
\[
  2\bigl(d_B(z)+d_A(y)\bigr)\leq d(z)+d(y)+2\leq 2k+1,
\]
as $zy$ is an edge. The left side is even, which proves~\ref{exch:cut}.
\end{proof}

\section{A terminal class of size \texorpdfstring{$s+1$}{s+1}}\label{sec:terminal}

We use Lemma~\ref{lem:exchange} to find a terminal class of size $s+1$ and to bound the sum of $q-|S_z|$ over the vertices $z$ of this class with $S_z\neq\emptyset$.
Let $X$ be a terminal class. By Lemma~\ref{lem:setup}\ref{setup:meet}, $d_A(y)\geq a$ for $y\in B$, so Lemma~\ref{lem:exchange}\ref{exch:cut} implies
\begin{equation}\label{eq:dB}
  d_B(z)\leq k-d_A(y)\leq q \qquad(z\in X,\ y\in S_z).
\end{equation}
In particular, $|S_z|\leq q$ whenever $S_z\neq\emptyset$, since $S_z\subseteq N_B(z)$.

For $X\in\cA$, each vertex $y\in B$ has a neighbor in $X$ by Lemma~\ref{lem:setup}\ref{setup:meet}. We count $y$ once for each of its neighbors $z$ in $X$, and once more in $|S_z|$ if $z$ is its only neighbor in $X$. Thus
\begin{equation}\label{eq:twice}
   2|B|\leq\sum_{z\in X}\bigl(d_B(z)+|S_z|\bigr) \qquad(X\in\cA).
\end{equation}

Recall that $|B|=qs+c+1+\sigma$, where $c$ is the number of inaccessible classes of prescribed size $s+1$.

\begin{lemma}\label{lem:terminal}
There is a terminal class $W$ of size $s+1$ such that $d_B(z)\leq2q$ for every $z\in W$ and
\begin{equation}\label{eq:deficit}
  \sum_{z\in W,\,S_z\ne\emptyset}\bigl(q-|S_z|\bigr)\leq 2(q-c-1-\sigma).
\end{equation}
\end{lemma}

To find $W$, we select terminal classes as in Lemma~5 of~\cite{KK2008ore}. We also need that every vertex $z$ of a selected class has a neighbor in all but at most one of the accessible classes outside the selected family, which yields the lower bound on $d_A(z)$ in Lemma~\ref{lem:select}. In the proof of Lemma~\ref{lem:terminal}, we use this bound for the vertices $z$ with $S_z=\emptyset$.
For $Y\in\cA$ let $T_Y$ consist of the classes $X\in\cA\setminus\{Y\}$ for which every path from $X$ to $R$ contains $Y$.
Thus an accessible class $Y$ is terminal if and only if $T_Y=\emptyset$.
If $X\in T_Y$, then
\begin{equation}\label{eq:nested}
  T_X\subsetneq T_Y.
\end{equation}
Indeed, let $Z\in T_X$. Every path from $Z$ to $R$ contains $X$, and its part from $X$ to $R$ contains $Y$.
If $Z$ were $Y$, such a path would meet $Y$ again after $X$. Hence $Z\in T_Y$, so $T_X\subseteq T_Y$.
The inclusion is strict, since $X\in T_Y$ and $X\notin T_X$.

\begin{lemma}\label{lem:select}
There is a nonempty family $\cT\subseteq\cA$ with the following properties.
\begin{enumerate}[label=\upshape(\roman*)]
\item\label{select:terminal} Every class in $\cT$ is terminal.
\item\label{select:degree} Every vertex $z$ in a class of $\cT$ satisfies $d_A(z)\geq a-1-|\cT|$.
\end{enumerate}
\end{lemma}

\begin{proof}
For $a=1$, we take $\cT=\{R\}$. Otherwise $T_R$ is nonempty.
Among the classes $X_0$ with $T_{X_0}\ne\emptyset$, we choose one with $|T_{X_0}|$ as small as possible, and let $\cT=T_{X_0}$.
Each $X\in\cT$ satisfies $T_X=\emptyset$ by~\eqref{eq:nested} and the choice of $X_0$, so $X$ is terminal.
If $Y\in\cA\setminus(\cT\cup\{X_0\})$, there is a path from $Y$ to $R$ avoiding $X_0$.
For $X\in\cT$, an arc $XY$ would give a walk, and hence a path, from $X$ to $R$ avoiding $X_0$, contrary to $X\in T_{X_0}$.
Thus every vertex of $X$ has a neighbor in each of the $a-1-|\cT|$ such classes $Y$.
\end{proof}

\begin{proof}[Proof of Lemma~\ref{lem:terminal}]
Let $\cT$ be as in Lemma~\ref{lem:select} and set $t=|\cT|$.
Its classes are terminal. Hence if $z$ lies in a class of $\cT$ and $S_z\neq\emptyset$, then $S_z$ is a clique by Lemma~\ref{lem:exchange}\ref{exch:clique} and $d_B(z)\leq q$ by~\eqref{eq:dB}.

We will send at least $2t$ units of charge from each vertex of $B$ to the classes in $\cT$, with at most $2q$ units reaching any one vertex.

For each $y\in B$, let $t_y$ be the number of classes of $\cT$ in which $y$ has exactly one neighbor.
Each of the other $t-t_y$ classes contains at least two neighbors of $y$, and $y$ has a neighbor in every accessible class by Lemma~\ref{lem:setup}\ref{setup:meet}, so $d_A(y)\geq a+t-t_y$.
The rule for $y$ depends on whether $t_y>d_B(y)$.
\begin{itemize}
\item If $t_y>d_B(y)$, then $y$ sends $2t/t_y$ units to its unique neighbor $z$ in each of these $t_y$ classes, so that $y\in S_z$.
\item If $t_y\leq d_B(y)$, then $y$ sends one unit to every neighbor in a class of $\cT$, and a second unit to each neighbor $z$ for which $y\in S_z$.
\end{itemize}
Under the first rule, $y$ sends $2t$ units in total. Under the second rule, each class of $\cT$ receives at least two units from $y$, since it contains two neighbors of $y$ or one neighbor $z$ with $y\in S_z$.

Let $z$ receive charge. If $S_z=\emptyset$, then $z$ receives charge only under the second rule, at most one unit from each neighbor in $B$.
Each vertex $y$ that sends charge to $z$ has $d_B(y)\geq t_y$, so $d(y)\geq d_A(y)+t_y\geq a+t$.
Also $d(z)\geq a-1-t+d_B(z)$ by Lemma~\ref{lem:select}\ref{select:degree}.
Adding these two inequalities and using $d(z)+d(y)\leq2k-1$, we obtain $d_B(z)\leq2q$. Hence $z$ receives at most $2q$ units.

If $S_z\ne\emptyset$, then $d_B(z)\leq q$ by~\eqref{eq:dB}. We show that $z$ receives at most one unit from each neighbor in $B\setminus S_z$, and at most $2|S_z|+2(q-d_B(z))$ units from the vertices of $S_z$ together.
Let $y\in S_z$ use the first rule. Then $t_y\geq d_B(y)+1\geq|S_z|$, since $S_z$ is a clique containing $y$.
Hence, by $d_A(y)\geq a+t-t_y$ and~\eqref{eq:dB}, the charge from $y$ is at most
\[
   \frac{2t}{t_y}=2+\frac{2(t-t_y)}{t_y}
   \leq 2+\frac{2(d_A(y)-a)}{|S_z|}
   \leq 2+\frac{2(q-d_B(z))}{|S_z|}.
\]
A member of $S_z$ using the second rule sends two units, which is within this bound since $d_B(z)\leq q$. A neighbor of $z$ in $B$ outside $S_z$ sends at most one unit, since it sends to $z$ only under the second rule.
Summing over $S_z$ and using $|S_z|\leq d_B(z)$, we obtain that $z$ receives at most
\[
  d_B(z)-|S_z|+2|S_z|+2(q-d_B(z))=2q-d_B(z)+|S_z|\leq2q.
\]

The uncolored vertex lies in $B$ and sends at least $2t>0$ units, and each vertex receives at most $2q$ units, so $q\geq1$.

Since $|B|=qs+c+1+\sigma>qs$, the total charge exceeds $2qts$, so more than $ts$ vertices receive charge.
Some class $W\in\cT$ therefore contains at least $s+1$ vertices that receive charge. Since no class has more than $s+1$ vertices, all its vertices receive charge, $|W|=s+1$, and $d_B(z)\leq2q$ for each $z\in W$.
By Lemma~\ref{lem:select}\ref{select:terminal} the class $W$ is terminal.

We apply~\eqref{eq:twice} to $W$. Each summand is at most $2q$. When $S_z\ne\emptyset$, it is at most $q+|S_z|$ by~\eqref{eq:dB}. Thus
\[
   2|B|\leq 2q(s+1)-\sum_{z\in W,\,S_z\ne\emptyset}\bigl(q-|S_z|\bigr).
\]
Substituting $|B|=qs+c+1+\sigma$ yields~\eqref{eq:deficit}.
\end{proof}

\section{Completing the coloring}
\label{sec:completion}

Let $W$ be a terminal class of size $s+1$ as in Lemma~\ref{lem:terminal}. Since $W$ is accessible and $|W|=s+1>|R|$, we have $W\neq R$ and $b(W)=s+1$.
We fix a path $P$ from $W$ to $R$ in $H$ and a vertex $x\in W$ movable to the second class of $P$. Moving one vertex along each arc of $P$ fills $R$ and leaves the $s$ vertices of $W-x$ to color together with $B$.
We cannot simply move a vertex of $B$ into $W-x$: since $S_x=\emptyset$ by Lemma~\ref{lem:movable}, every vertex of $B$ has a neighbor in $W-x$.
We therefore consider a new coloring of $B\cup(W-x)$.

Let $\cM$ consist of $W$ and the $c$ inaccessible classes of prescribed size $s+1$, and let $\cO$ consist of the other inaccessible classes.
We use the classes in $\cO\cup\cM$ as the names of the colors and look for a $\bb_{\cO\cup\cM}$-coloring of $G[B\cup(W-x)]$, in which each color $X$ is used on exactly $b(X)$ vertices.
The inaccessible classes have their prescribed sizes and partition $B$ minus the uncolored vertex, so their sizes sum to $|B|-1$ and the sizes of all colors sum to $|B|+s=|B\cup(W-x)|$.

Every $\bb_{\cO\cup\cM}$-coloring of $G[B\cup(W-x)]$ extends to a $\bb$-coloring of $G$. Indeed, we apply Lemma~\ref{lem:shift} with $v=x$ to $P$ without its first class $W$ and keep the classes of $\cA\setminus\{W\}$ not on $P$. This partitions $A\setminus(W-x)$ into independent sets of the prescribed sizes.

We first fill as much of $W-x$ as possible with colors of $\cO$ used nowhere else.
If this fills $W-x$, we color $G[B]$ by induction.
Otherwise, in Case~1 we use cliques $S_z+z$ of order $q+1$, and in Cases~2 and~3 a single color on the rest of $W-x$ and some vertices of $B$.
In Case~2, we choose its vertices in $B$ before placing the colors of $\cM$, and in Case~3 after.

\subsection{Colors used only on \texorpdfstring{$W-x$}{W-x}}\label{sub:only-W}

Each color of $\cO$ has prescribed size at most $s$.
Let $\cO_1\subseteq\cO$ be a family whose prescribed sizes sum to at most $s$, with this sum as large as possible.
Each color $X\in\cO_1$ will be used on $b(X)$ vertices of $W-x$.
As $|W-x|=s$, this leaves $h=s-\sum_{X\in\cO_1}b(X)\geq0$ vertices for the other colors.

If $h=0$, the colors of $\cO_1$ fill $W-x$.
The colors of $\cM$ and $\cO\setminus\cO_1$ have prescribed sizes summing to $|B|$. Exactly $c+1$ of these sizes equal $s+1$, and $c+1\leq|B|-qs$ since $\sigma\geq0$.
By Lemma~\ref{lem:setup}\ref{setup:theta} and induction with parameter $q$, we color $G[B]$ with these sizes.
From now on let $h\geq1$.

For every $X\in\cO\setminus\cO_1$, we have
\begin{equation}
\label{eq:range}
h+1\leq b(X)\leq s-h\quad\text{and}\quad b(X)\geq b_0.
\end{equation}
Indeed, if $b(X)\leq h$, then $\cO_1\cup\{X\}$ would have a larger sum, still at most $s$. If $b(X)>s-h$, then $\{X\}$ alone would have a larger sum, at most $s$ as $X\in\cO$. The first bound gives $b(X)\geq2$, so $b(X)\geq b_0$, since $b_0$ is the smallest entry of $\bb$ larger than $1$.

We next compute the total prescribed size of $\cO\setminus\cO_1$, which we use again in Cases~1 and~3, and use $b_0$ to deduce $h\leq \sigma$.
Set $q'=q-c-1$. In Case~3, we lower the parameter of the induction by one for each of the $c+1$ colors of size $s+1$, which leaves $q'$.
The right side of~\eqref{eq:deficit} is $2(q'-\sigma)$, and its left side is nonnegative by~\eqref{eq:dB}, so $q'\geq \sigma$. Also $\sigma\geq0$ by Lemma~\ref{lem:setup}\ref{setup:size}.
Subtracting the sizes in $\cM$ and in $\cO_1$ from the total $|B|+s$, we find that the sizes in $\cO\setminus\cO_1$ sum to
\[
(|B|+s)-(c+1)(s+1)-(s-h)=q's+\sigma+h>0.
\]
As this sum is positive, $\cO\setminus\cO_1$ is nonempty, and $b_0\leq s-h$ by~\eqref{eq:range}.
Since $R$ is accessible and $b(R)=b_0\leq s$, Lemma~\ref{lem:setup}\ref{setup:size} and the bound $q'\geq \sigma$ give
\begin{equation}
\label{eq:h}
  1\leq h\leq s-b_0\leq \sigma\leq q'.
\end{equation}
In particular, $q=q'+c+1\geq2$.

Suppose we were to use a color $Y\in\cO\setminus\cO_1$ of size $h+\ell$ on the remaining $h$ vertices of $W-x$ and on $\ell$ vertices of $B$.
Even if these vertices form an independent set, induction on the rest of $B$ with parameters $q,s$ would require
\[
  |B|-\ell-qs\geq c+1,
  \qquad\text{or equivalently}\qquad \ell\leq \sigma.
\]
The bound in~\eqref{eq:h} controls $h$ but gives no such bound on $\ell$.
We overcome this difficulty by reducing $s$ in Case~1, reducing $q$ in Case~2, and reducing both parameters in Case~3.

\subsection{Case 1: cliques of order \texorpdfstring{$q+1$}{q+1}}

Suppose at least $h$ vertices $z$ of $W-x$ satisfy $|S_z|=q$. Choose $h$ such vertices $z_1,\dots,z_h$ and let $Z_i=S_{z_i}+z_i$ for $1\leq i\leq h$.
We show that each $Z_i$ is a clique of order $q+1$ with at most one edge to the rest of $B\cup(W-x)$. We will use the same $q+1$ colors on each clique, so outside the cliques we can reduce the prescribed size of each of these colors by $h$.
We have $d_B(z_i)\leq q$ by~\eqref{eq:dB}, so $N_B(z_i)=S_{z_i}$. As $S_{z_i}$ is a clique by Lemma~\ref{lem:exchange}\ref{exch:clique}, $Z_i$ is a clique of order $q+1$.
Every vertex of $S_{z_i}$ has $z_i$ as its only neighbor in $W$, so the sets $Z_i$ are disjoint.
As $W$ is independent and $N_B(z_i)=S_{z_i}$, every edge from $Z_i$ to the rest of $B\cup(W-x)$ joins $S_{z_i}$ to $B\setminus S_{z_i}$.

Any two vertices $u,v$ of $S_{z_i}$ are adjacent and have $q-1$ neighbors each in $S_{z_i}$. By Lemma~\ref{lem:setup}\ref{setup:theta}, $d_B(u)+d_B(v)\leq2q-1$, so at most one edge joins $\{u,v\}$ to $B\setminus S_{z_i}$. As $|S_{z_i}|=q\geq2$, there is at most one edge from $S_{z_i}$ to $B\setminus S_{z_i}$.

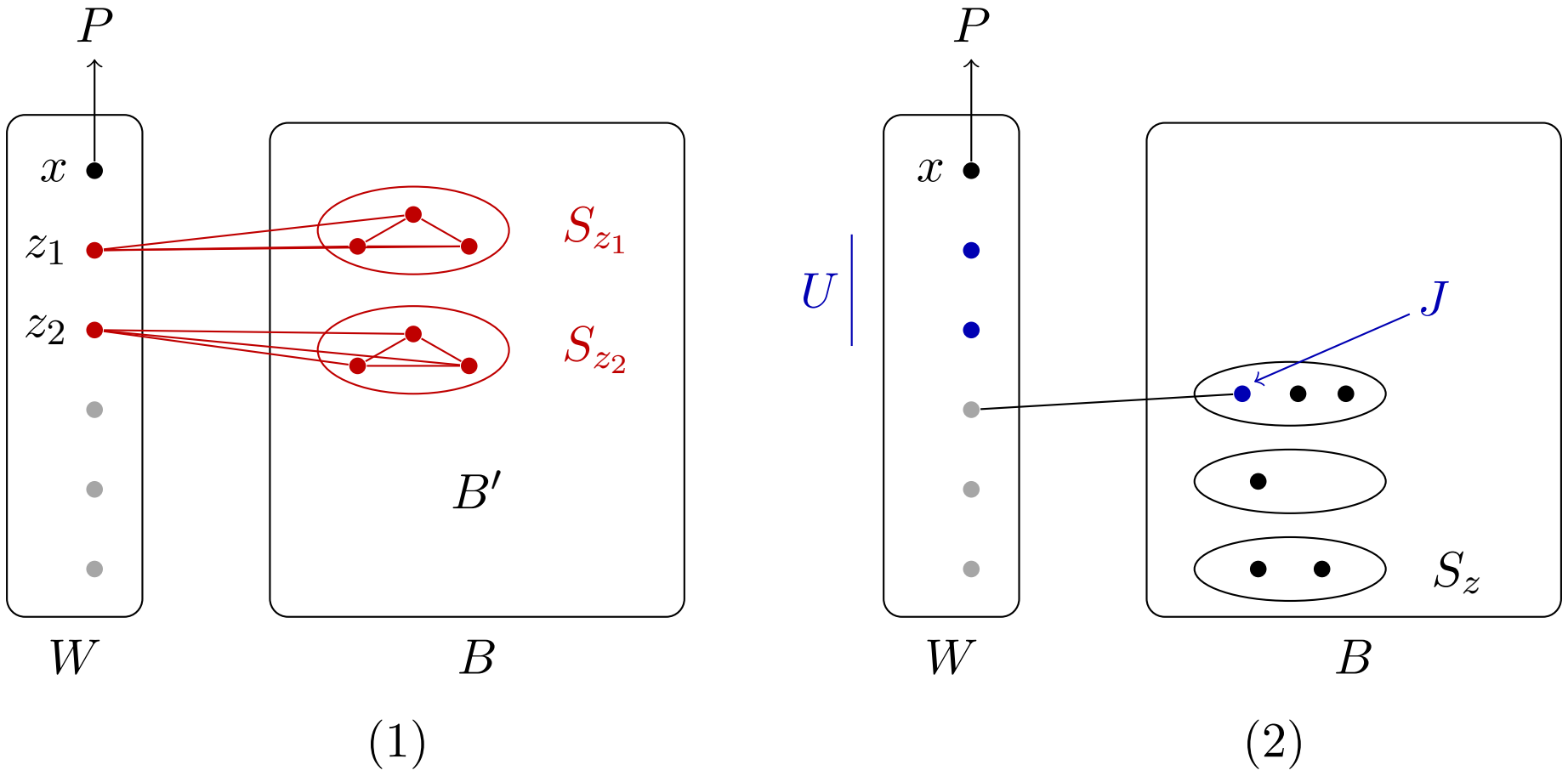
\begin{figure}[t]
\centering
\begin{tikzpicture}[scale=0.62,
  v/.style={circle,fill=black,inner sep=1.3pt},
  g/.style={circle,fill=black!35,inner sep=1.3pt},
  r/.style={circle,fill=red!75!black,inner sep=1.3pt},
  b/.style={circle,fill=blue!70!black,inner sep=1.3pt}]
\begin{scope}
\draw[rounded corners] (-1.1,-0.6) rectangle (0.6,5.7);
\node at (-0.25,-1.1) {$W$};
\draw[rounded corners] (2.2,-0.6) rectangle (7.4,5.6);
\node at (4.8,-1.1) {$B$};
\node[v,label=left:{$x$}] (x) at (0,5) {};
\draw[->] (x) -- (0,6.4) node[above] {$P$};
\node[r,label=left:{$z_1$}] (z1) at (0,4) {};
\node[r,label=left:{$z_2$}] (z2) at (0,3) {};
\foreach \y in {2,1,0} \node[g] at (0,\y) {};
\draw[red!75!black] (4,4.25) ellipse (1.2 and 0.55);
\draw[red!75!black] (4,2.75) ellipse (1.2 and 0.55);
\foreach \i/\t/\u in {1/3.3/0,2/4/0.4,3/4.7/0} {
  \node[r] (a\i) at (\t,4.05+\u) {};
  \draw[red!75!black] (z1) -- (a\i);
  \node[r] (c\i) at (\t,2.55+\u) {};
  \draw[red!75!black] (z2) -- (c\i);
}
\draw[red!75!black] (a1) -- (a2) -- (a3) -- (a1);
\draw[red!75!black] (c1) -- (c2) -- (c3) -- (c1);
\node[red!75!black] at (6.3,4.25) {$S_{z_1}$};
\node[red!75!black] at (6.3,2.75) {$S_{z_2}$};
\node at (4.8,1) {$B'$};
\node at (3.8,-2.2) {(1)};
\end{scope}
\begin{scope}[xshift=11cm]
\draw[rounded corners] (-1.1,-0.6) rectangle (0.6,5.7);
\node at (-0.25,-1.1) {$W$};
\draw[rounded corners] (2.2,-0.6) rectangle (7.4,5.6);
\node at (4.8,-1.1) {$B$};
\node[v,label=left:{$x$}] (x) at (0,5) {};
\draw[->] (x) -- (0,6.4) node[above] {$P$};
\node[b] at (0,4) {};
\node[b] at (0,3) {};
\draw[blue!70!black] (-1.5,2.8) -- (-1.5,4.2);
\node[blue!70!black] at (-1.9,3.5) {$U$};
\foreach \y in {2,1,0} \node[g] (w\y) at (0,\y) {};
\foreach \y/\h in {2/2.2,1/1.1,0/0} {
  \draw (4,\h) ellipse (1.2 and 0.4);
}
\node[b] (j1) at (3.4,2.2) {};
\node[v] at (4.1,2.2) {};
\node[v] at (4.7,2.2) {};
\node[v] at (3.6,1.1) {};
\node[v] at (3.6,0) {};
\node[v] at (4.4,0) {};
\draw (w2) -- (j1);
\node[blue!70!black] at (5.8,3.4) {$J$};
\draw[blue!70!black,->] (5.5,3.2) -- (3.55,2.35);
\node at (6.1,-0.05) {$S_z$};
\node at (3.8,-2.2) {(2)};
\end{scope}
\end{tikzpicture}
\caption{The two ways of using $W-x$, drawn for $h=2$. Only some vertices and edges are shown. The colors of $\cO_1$ are used on the gray vertices. (1) In Case~1, we use each of $q+1$ colors on one vertex of each red clique $Z_i=S_{z_i}+z_i$, and $B'$ consists of the vertices of $B$ outside these cliques. (2) In Cases~2 and~3, the color $Y$ of Section~\ref{sub:W-and-B} is used on the blue set $U\cup J$, where $U\subseteq W-x$ and $J\subseteq B$. The ellipses in $B$ are cliques $S_z$ with $z\in W$, and here $J$ consists of one vertex of one of them.}
\label{fig:placing}
\end{figure}

We use the colors of $\cO_1$ on the $s-h$ vertices of $W-x$ outside the cliques $Z_i$, as in Figure~\ref{fig:placing}(1).

For the cliques, we use the $c+1$ colors of $\cM$ and $q'+1$ further colors, $q+1$ in all.
The prescribed sizes in $\cO\setminus\cO_1$ are at most $s-h$ by~\eqref{eq:range} and sum to $q's+\sigma+h>q'(s-h)$, so $\cO\setminus\cO_1$ has at least $q'+1$ colors.
Let $\cO_2$ consist of $q'+1$ of them.

Let $B'=B\setminus(S_{z_1}\cup\dots\cup S_{z_h})$, so $|B'|=|B|-qh$.
On $B'$, we still need $b(X)-h$ vertices of each color $X\in\cO_2\cup\cM$ and $b(X)$ vertices of each color $X\in\cO\setminus(\cO_1\cup\cO_2)$.
These sizes sum to $|B|+s-(s-h)-h(q+1)=|B'|$.
By~\eqref{eq:range}, all sizes are positive, the $c+1$ sizes from $\cM$ equal $s-h+1$, and the others are at most $s-h$.
Lowering $s$ by $h$ lowers $qs$ by the number $qh$ of vertices removed from $B$, so
\[
|B'|-q(s-h)=|B|-qs=c+1+\sigma\geq c+1,
\]
as Theorem~\ref{thm:general} requires.
By Lemma~\ref{lem:setup}\ref{setup:theta}, the induced subgraph $G[B']$ has $\theta(G[B'])\leq2q-1$.
We apply induction with parameter $q$ and with $s-h$ in place of $s$ to obtain a coloring of $G[B']$ with these sizes.

We color $Z_1,\dots,Z_h$ in turn, using each color of $\cO_2\cup\cM$ on one vertex of each $Z_i$.
Within $G[B\cup(W-x)]$, at most one edge joins $Z_i$ to an already colored vertex, and if there is one, we give its end in $Z_i$ a color different from that of its other end.
Thus each color of $\cO_2\cup\cM$ is used on $h$ more vertices, which completes Case~1.

\subsection{A color shared by \texorpdfstring{$W-x$}{W-x} and \texorpdfstring{$B$}{B}}\label{sub:W-and-B}

Suppose now that fewer than $h$ vertices $z$ of $W-x$ have $|S_z|=q$. In both remaining cases, we choose a color $Y\in\cO\setminus\cO_1$ and write $b(Y)=h+\ell$.
Then $\ell\geq1$ and $h+\ell\leq s-h$ by~\eqref{eq:range}, so $s\geq2h+\ell$.
We look for a set $U$ of $h$ vertices of $W-x$ and an independent set $J$ of $\ell$ vertices of $B$ with no edge between the two sets.
We use the color $Y$ on $U\cup J$.
The colors of $\cO_1$ fill the remaining $s-h$ vertices of $W-x$, as in Figure~\ref{fig:placing}(2).

We say that $I$ \emph{dominates} $D$ if each vertex of $D\setminus I$ has a neighbor in $I$.
We use the following lemma to choose $J$ in Cases~2 and~3 and the color classes of size $s+1$ in Case~3.

\begin{lemma}
\label{lem:dom}
Let $q,p\geq1$ be integers, and let $F$ be a graph on more than $q(p-1)$ vertices with $\theta(F)\leq2q-1$.
If $D\subseteq V(F)$ satisfies $\alpha(F[D])\leq p$, then $F$ has an independent set of size $p$ that dominates $D$.
\end{lemma}

\begin{proof}
We first show $\alpha(F)\geq p$. Every nonempty induced subgraph of $F$ has a vertex of degree at most $q-1$, since a subgraph of minimum degree at least $q\geq1$ would contain an edge whose ends have degree sum at least $2q$. Hence $F$ is $(q-1)$-degenerate and has a proper coloring with $q$ colors, one of whose classes has at least $|V(F)|/q>p-1$ vertices.

Now choose an independent set $I$ of size $p$ in $F$ with $|I\cap D|$ as large as possible.
We show that $I$ dominates $D$. Suppose that some $y\in D\setminus I$ has no neighbor in $I$.
If $I$ had a vertex $v\notin D$, then $I-v+y$ would be an independent set of size $p$ with more vertices in $D$.
Hence $I\subseteq D$, and $I+y$ is an independent set of size $p+1$ in $F[D]$, a contradiction to $\alpha(F[D])\leq p$.
\end{proof}

For an accessible class $X$ let $C_X=\bigcup_{z\in X}S_z$, the set of vertices of $B$ with exactly one neighbor in $X$.
If we choose $J\subseteq C_W$, then we can choose $U$ afterwards. Indeed, each vertex of $C_W$ has exactly one neighbor in $W$, so at least $s-\ell\geq h$ vertices of $W-x$ have no neighbor in $J$.
The nonempty sets $S_z$ with $z\in W$ are disjoint cliques of order at most $q$ and have union $C_W$.
Let $s'$ be their number.

Suppose $s'\geq\ell+1$. For $0\leq i\leq c+1$ and independent sets $I_1,\dots,I_i$, we show that more than $(q-i)(\ell-1)$ vertices of $C_W$ lie outside their union, as Lemma~\ref{lem:dom} with $q-i$ in place of $q$ and $p=\ell$ requires. We use $i=0$ in Case~2 and $i=c+1$ in Case~3, where, by~\eqref{eq:layer}, the graph left after removing the $c+1$ sets chosen for the colors of $\cM$ in Section~\ref{sub:given} has Ore-degree at most $2q'-1$.
Each of the $s'$ cliques $S_z$ contains at most one vertex of any $I_j$.
By~\eqref{eq:deficit}, $|C_W|\geq qs'-2(q'-\sigma)$, so
\begin{equation}
\label{eq:survive}
\bigl|C_W\setminus(I_1\cup\dots\cup I_i)\bigr|
\geq(q-i)s'-2(q'-\sigma)
\geq(q-i)(\ell+1)-2(q'-\sigma)
>(q-i)(\ell-1).
\end{equation}
As $i\leq c+1$, we have $q-i\geq q'\geq \sigma\geq1$. The second inequality in~\eqref{eq:survive} follows from $s'\geq\ell+1$, and the last is strict because the difference of its two sides is $2(q-i-q'+\sigma)\geq2\sigma>0$.

\subsection{Case 2: a set dominating \texorpdfstring{$B_0$}{B0}}\label{sub:case-two}

Recall that $B_0$ consists of the vertices of $B$ with exactly one neighbor in each accessible class. Suppose $\alpha(G[B_0])\leq\ell$. We seek an independent set $J$ of size $\ell$ that dominates $B_0$. Then every vertex of $B\setminus J$ will have at least $a+1$ neighbors outside $B\setminus J$, as needed for induction with $q-1$.
For the choice of $J$, it suffices to find an induced subgraph $F$ of $G[B]$ that contains $B_0$ and has more than $q(\ell-1)$ vertices. Here $q\geq1$ and $\theta(F)\leq2q-1$ by Lemma~\ref{lem:setup}\ref{setup:theta}, so Lemma~\ref{lem:dom} with $p=\ell$ and $D=B_0$ gives $J$. We also need $h$ vertices of $W-x$ with no neighbor in $J$.

If $s'\geq\ell+1$, we choose $J$ first, taking $F=G[C_W]$.
The set $C_W$ contains $B_0$, as every vertex of $B_0$ has exactly one neighbor in $W$, and $|C_W|>q(\ell-1)$ by~\eqref{eq:survive} with $i=0$.

If $s'\leq\ell$, we choose $U$ first. At least $s-s'\geq s-\ell\geq h$ vertices $z\in W-x$ have $S_z=\emptyset$.
Choose $h$ of these vertices for $U$, and let $B_U$ be the set of vertices of $B$ with no neighbor in $U$.
A vertex of $B_0$ with a neighbor $u\in U$ would lie in $S_u=\emptyset$, so $B_0\subseteq B_U$.
Every vertex of $U$ has at most $2q$ neighbors in $B$ by Lemma~\ref{lem:terminal}, so
\[
|B_U|\geq|B|-2qh=q(s-2h)+c+1+\sigma>q(\ell-1),
\]
as $s-2h\geq\ell$. Take $F=G[B_U]$. Then $J$ has no neighbor in $U$.

It remains to use the colors of $\cM$ and $\cO\setminus(\cO_1\cup\{Y\})$ on $B\setminus J$.
Their prescribed sizes sum to $|B\setminus J|=|B|-\ell$, since the colors of $\cO_1$ and $Y$ fill $(W-x)\cup J$.
Exactly $c+1$ of them equal $s+1$, and the others are at most $s$.
These sizes satisfy the hypotheses of Theorem~\ref{thm:general} with parameter $q-1$, since $|B\setminus J|-(q-1)s=c+1+\sigma+(s-\ell)\geq c+1$.

Every vertex $y\in B\setminus J$ has at least $a+1$ neighbors in $A\cup J$.
If $y\in B_0$, it has $a$ neighbors in $A$, and one in $J$ since $J$ dominates $B_0$.
Otherwise it has a neighbor in every accessible class by Lemma~\ref{lem:setup}\ref{setup:meet}, and two in some class by the definition of $B_0$.
So~\eqref{eq:drop} with $X=B\setminus J$ and $r=a+1$ yields $\theta(G[B\setminus J])\leq2(q-1)-1$. By induction with parameter $q-1$, the graph $G[B\setminus J]$ has a coloring with the sizes above.
This completes Case~2.

\section{Case 3: placing the colors of size \texorpdfstring{$s+1$}{s+1} first}\label{sec:lastcase}

It remains to consider the case in which fewer than $h$ vertices $z$ of $W-x$ have $|S_z|=q$ and $\alpha(G[B_0])\geq\ell+1$. We place the $c+1$ colors of $\cM$ entirely in $B$ before choosing the set $J$ for the color shared with $W-x$.
For each color of $\cM$, we need an independent set of size $s+1$ whose removal lowers the bound on the Ore-degree of the rest of $B$ by two. We will choose these sets using $c+1$ distinct terminal classes.

\begin{claim}
\label{cl:terminal}
In Case~3, there are at least $c+1$ terminal classes.
\end{claim}

\subsection{Coloring \texorpdfstring{$B$}{B} with the terminal classes given}\label{sub:given}

We first draw three consequences of $\alpha(G[B_0])\geq\ell+1$. Take an independent set of size $\ell+1$ in $G[B_0]$. Each of its vertices has exactly one neighbor in $W$ and exactly one in $R$.
The sets $S_z$ with $z\in W$ are cliques, so the vertices of the independent set have distinct neighbors in $W$. Hence $s'\geq\ell+1$, which we will use to find $J$.
They also have distinct neighbors in $R$, since $S_z\cap B_0$ is a clique for every $z\in R$ by Lemma~\ref{lem:exchange}\ref{exch:clique}.
So at least $\ell+1$ vertices $z\in R$ satisfy $S_z\cap B_0\neq\emptyset$, and $b_0-1=|R|\geq\ell+1$.
As $b_0\leq b(Y)=h+\ell$ by~\eqref{eq:range}, we have $h\geq2$.

We will use $\ell+1<2q'$ in the last application of induction and in the proof of Claim~\ref{cl:terminal}. Since $S_x=\emptyset$ by Lemma~\ref{lem:movable}, fewer than $h$ of the $s'$ nonempty sets $S_z$ with $z\in W$ have order $q$.
Each nonempty $S_z$ with $z\in W$ of order less than $q$ contributes at least one to the left side of~\eqref{eq:deficit}, whose right side is $2(q'-\sigma)$, so there are at most $2(q'-\sigma)$ such sets. Hence, as $s'\geq\ell+1$,
\[
\ell+1\leq s'\leq h-1+2(q'-\sigma)<2q',
\]
where the last inequality uses $h\leq \sigma$ from~\eqref{eq:h}.

By Claim~\ref{cl:terminal}, we can choose distinct terminal classes $L_1,\dots,L_{c+1}$. We order the colors of $\cM$ and use $L_i$ to choose the set $I_i$ for the $i$th color.
For $1\leq i\leq c+2$, after choosing $I_1,\dots,I_{i-1}$, we write $B_{<i}=B\setminus(I_1\cup\dots\cup I_{i-1})$.
For $1\leq i\leq c+1$, we want each vertex of $B_{<i}\setminus I_i$ to have at least two neighbors in $L_i\cup I_i$. By Lemma~\ref{lem:setup}\ref{setup:meet}, each such vertex has a neighbor in $L_i$. Those with exactly one neighbor there lie in $C_{L_i}\cap B_{<i}$, so it suffices to choose $I_i$ as an independent set of size $s+1$ in $B_{<i}$ that dominates $C_{L_i}\cap B_{<i}$.

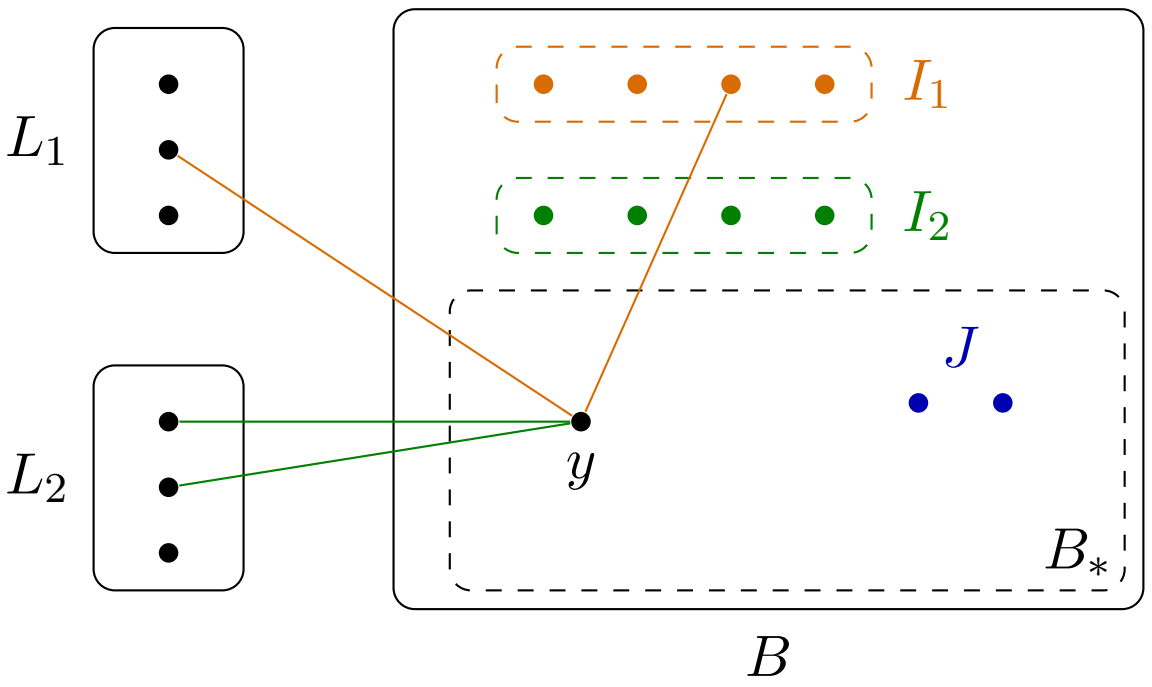
\begin{figure}[htbp]
\centering
\begin{tikzpicture}[scale=0.62,
  v/.style={circle,fill=black,inner sep=1.3pt},
  o/.style={circle,fill=orange!85!black,inner sep=1.3pt},
  gr/.style={circle,fill=green!50!black,inner sep=1.3pt},
  b/.style={circle,fill=blue!70!black,inner sep=1.3pt}]
\draw[rounded corners] (-0.8,3.2) rectangle (0.8,5.6);
\node at (-1.4,4.4) {$L_1$};
\draw[rounded corners] (-0.8,-0.4) rectangle (0.8,2.0);
\node at (-1.4,0.8) {$L_2$};
\node[v] (a1) at (0,5) {};
\node[v] (a2) at (0,4.3) {};
\node[v] (a3) at (0,3.6) {};
\node[v] (c1) at (0,1.4) {};
\node[v] (c2) at (0,0.7) {};
\node[v] (c3) at (0,0) {};
\draw[rounded corners] (2.4,-0.6) rectangle (10.4,5.8);
\node at (6.4,-1.1) {$B$};
\draw[dashed,rounded corners,orange!85!black] (3.5,4.6) rectangle (7.5,5.4);
\node[orange!85!black] at (8.1,5.0) {$I_1$};
\foreach \t in {4,5,6,7} \node[o] (i\t) at (\t,5.0) {};
\draw[dashed,rounded corners,green!50!black] (3.5,3.2) rectangle (7.5,4.0);
\node[green!50!black] at (8.1,3.6) {$I_2$};
\foreach \t in {4,5,6,7} \node[gr] at (\t,3.6) {};
\draw[dashed,rounded corners] (3.0,-0.4) rectangle (10.2,2.8);
\node at (9.7,0.0) {$B_*$};
\node[v,label=below:{$y$}] (y) at (4.4,1.4) {};
\draw[orange!85!black] (y) -- (a2);
\draw[orange!85!black] (y) -- (i6);
\draw[green!50!black] (y) -- (c1);
\draw[green!50!black] (y) -- (c2);
\node[b] at (8.0,1.6) {};
\node[b] at (8.9,1.6) {};
\node[blue!70!black] at (8.45,2.2) {$J$};
\end{tikzpicture}
\caption{Case~3, drawn for $c+1=2$. Only some vertices and edges are shown. The colors of $\cM$ are used on $I_1$ and $I_2$. The black dashed set $B_*$ is the rest of $B$ after $I_1$ and $I_2$ are removed. The vertex $y\in B_*$ has at least two neighbors in $L_j\cup I_j$ for each $j=1,2$. It has exactly one neighbor in the terminal class $L_1$, so it has a neighbor in $I_1$, and it has two neighbors in $L_2$. The blue set $J$ lies in $C_W\cap B_*$.}
\label{fig:case3}
\end{figure}

Let $1\leq i\leq c+2$ and suppose that $I_1,\dots,I_{i-1}$ have been chosen. We bound $\theta(G[B_{<i}])$.
Let $y\in B_{<i}$ and $1\leq j<i$.
If $y$ has exactly one neighbor in $L_j$, then $y\in C_{L_j}\cap B_{<j}$ and $y\notin I_j$, so $y$ has a neighbor in $I_j$.
Otherwise $y$ has at least two neighbors in $L_j$ by Lemma~\ref{lem:setup}\ref{setup:meet}.
Thus $y$ has at least two neighbors in each of the $i-1$ disjoint sets $L_j\cup I_j$ with $j<i$, as in Figure~\ref{fig:case3}. With one neighbor in each of the other $a-i+1$ accessible classes, $y$ has at least $a+i-1$ neighbors outside $B_{<i}$.
Hence~\eqref{eq:drop} with $X=B_{<i}$ and $r=a+i-1$ yields
\begin{equation}
\label{eq:layer}
\theta(G[B_{<i}])\leq2(q-i+1)-1.
\end{equation}

For $i\leq c+1$, we now choose $I_i$.
The nonempty sets $S_z\cap B_{<i}$ with $z\in L_i$ are cliques by Lemma~\ref{lem:exchange}\ref{exch:clique}. They cover $C_{L_i}\cap B_{<i}$ and there are at most $|L_i|\leq s+1$ of them. Hence $\alpha(G[C_{L_i}\cap B_{<i}])\leq s+1$.
Moreover $q-i+1\geq q'+1\geq1$, as Lemma~\ref{lem:dom} requires. As $|B|=qs+c+1+\sigma$, we have
\[
|B_{<i}|=|B|-(i-1)(s+1)=(q-i+1)s+(c+2-i)+\sigma>(q-i+1)s.
\]
We apply Lemma~\ref{lem:dom} to $F=G[B_{<i}]$ with $q-i+1$ in place of $q$, $p=s+1$ and $D=C_{L_i}\cap B_{<i}$, using~\eqref{eq:layer}, and obtain $I_i$.

We use the colors of $\cM$ on $I_1,\dots,I_{c+1}$, and write $B_*=B_{<c+2}$ for the rest of $B$.
It has $|B|-(c+1)(s+1)=q's+\sigma$ vertices, where $q'\geq \sigma\geq1$.
By~\eqref{eq:layer} with $i=c+2$, every induced subgraph of $G[B_*]$ satisfies $\theta\leq2q'-1$.

We now choose $J$. Since $s'\geq\ell+1$, we have $|C_W\cap B_*|>q'(\ell-1)$ by~\eqref{eq:survive} with $i=c+1$.
We apply Lemma~\ref{lem:dom} to $G[C_W\cap B_*]$ with $q'$ in place of $q$, $p=\ell$ and $D=\emptyset$ to obtain an independent set $J$ of size $\ell$.
We then choose $U$ from the vertices of $W-x$ with no neighbor in $J$, as in Section~\ref{sub:W-and-B}.

It remains to use the colors of $\cO\setminus(\cO_1\cup\{Y\})$ on $B_*\setminus J$.
The sizes in $\cO\setminus\cO_1$ sum to $q's+\sigma+h$, so after subtracting $b(Y)=h+\ell$ they sum to $q's+\sigma-\ell=|B_*\setminus J|$.
By~\eqref{eq:range}, each remaining size is at most $s-h$. There are thus no entries equal to $s-h+1$, so Theorem~\ref{thm:general} requires $q's+\sigma-\ell\geq q'(s-h)$.
As $\ell+1<2q'$ and $h\geq2$, we have $\ell<2q'\leq q'h$. Hence $q's+\sigma-\ell>q'(s-h)$, since $\sigma\geq0$.
By~\eqref{eq:layer} with $i=c+2$, the graph $G[B_*\setminus J]$ has Ore-degree at most $2q'-1$. We apply induction with parameter $q'<k$ and with $s-h$ in place of $s$ to color it with these sizes.
This completes Case~3.

\subsection{Counting terminal classes}\label{sub:count-terminal}

It remains to prove Claim~\ref{cl:terminal}. As in~\eqref{eq:twice}, we count neighbors in $R$, whose prescribed size $b_0$ is the smallest entry larger than one.

\begin{proof}[Proof of Claim~\ref{cl:terminal}]
For each accessible class other than $R$, retain the first arc of a shortest path to $R$ in $H$.
The distance to $R$ decreases by one along every retained arc, so these arcs form a spanning tree of $H[\cA]$ directed towards $R$.
Every arc entering $R$ is retained.
Each branch at $R$ contains a leaf, and every such leaf is terminal since the tree paths from all other accessible classes to $R$ avoid it.
Thus there are at least as many terminal classes as classes with an arc to $R$.

It therefore suffices to show that at least $c+1$ classes have an arc to $R$.
Suppose to the contrary that exactly $c_0\leq c$ classes have an arc to $R$.
Let $A_0$ be the union of the $a_0=a-1-c_0$ classes in $\cA\setminus\{R\}$ with no arc to $R$.
Set
\[
\tau=2k-1-a-c_0=a_0+2q.
\]
For $z\in R$, let $f(z)$ count the neighbors of $z$ in $A_0$ and in $B$, where a neighbor in $B$ counts twice if $z$ is its only neighbor in $R$:
\[
f(z)=d_{A_0}(z)+d_B(z)+|S_z|.
\]
We show that $\sum_{z\in R}f(z)$ is greater than $\tau s$ and less than $\tau(s-2)$.
Each vertex of $A_0$ has a neighbor in $R$, since its class has no arc to $R$. Adding this count to~\eqref{eq:twice} for $X=R$, we obtain
\begin{equation}
\label{eq:rootlower}
\sum_{z\in R}f(z)\geq|A_0|+2|B|.
\end{equation}

We claim that for every $z\in R$,
\begin{equation}
\label{eq:fbound}
f(z)\leq2\tau,\qquad\text{and}\quad f(z)\leq\tau+1\quad\text{if }S_z\cap B_0\neq\emptyset.
\end{equation}
Note that $\tau=k+q-1-c_0\geq k$, as $q\geq c+1>c_0$. If $S_z=\emptyset$, then $f(z)\leq d(z)\leq2k-1<2\tau$.

Suppose next that $y\in S_z$. Then $zy$ is an edge, so $d(z)+d(y)\leq2k-1$.
We first show that every class with an arc to $R$ contains a neighbor of $z$ or two neighbors of $y$.
Let $X$ be such a class in which $z$ has no neighbor. By Lemma~\ref{lem:setup}\ref{setup:meet}, $y$ has a neighbor in $X$.
Suppose it has exactly one, and take a vertex $v\in X$ movable to $R$.
By Lemma~\ref{lem:movable} for the path $XR$, $S_v=\emptyset$, so $v$ is not the neighbor of $y$ in $X$. We replace $R$ and $X$ by
\[
R-z+v+y\qquad\text{and}\qquad X-v+z.
\]
Both $v$ and $y$ miss $R-z$ and are nonadjacent, while $z$ has no neighbor in $X$. 
Thus the two sets are independent and have sizes $b_0$ and $b(X)$ respectively. Together with the other accessible classes they form a $\bb_{\cA}$-coloring of $G[A+y]$, contrary to Lemma~\ref{lem:setup}\ref{setup:noA}.

Recall that $y$ has a neighbor in each of the $a$ accessible classes.
By the previous paragraph, each of the $c_0$ classes with an arc to $R$ contains a further neighbor of $y$ or a neighbor of $z$.
These $c_0$ classes lie outside $A_0\cup R$, so $d(z)+d(y)\geq d_{A_0}(z)+d_B(z)+d_B(y)+a+c_0$.
Since $d(z)+d(y)\leq2k-1$, we obtain
\[
d_{A_0}(z)+d_B(z)+d_B(y)\leq2k-1-a-c_0=\tau.
\]
Hence $f(z)\leq\tau+|S_z|-d_B(y)$ for every $y\in S_z$. As $|S_z|\leq d_B(z)\leq\tau$, we get $f(z)\leq2\tau$.
If $y\in S_z\cap B_0$, then $y$ is adjacent to every vertex of $S_z-y$ by Lemma~\ref{lem:exchange}\ref{exch:clique} with $X=R$, so $d_B(y)\geq|S_z|-1$ and $f(z)\leq\tau+1$.

The classes of $A_0$ have their prescribed sizes, so $|A_0|\geq a_0s-\sigma$ by Lemma~\ref{lem:setup}\ref{setup:size}. With $|B|=qs+c+1+\sigma$, the lower bound~\eqref{eq:rootlower} gives
\[
\sum_{z\in R}f(z)\geq a_0s-\sigma+2(qs+c+1+\sigma)>(a_0+2q)s=\tau s.
\]
For the upper bound, recall from Section~\ref{sub:given} that at least $\ell+1$ vertices $z\in R$ satisfy $S_z\cap B_0\neq\emptyset$, and that $\ell+1<2q'$. These vertices have $f(z)\leq\tau+1$, and the others have $f(z)\leq2\tau$, by~\eqref{eq:fbound}. Since $b_0\leq h+\ell$ and $b_0\leq s-h$ by~\eqref{eq:range}, we have $2|R|=2b_0-2\leq s+\ell-2$. Hence
\[
\begin{aligned}
\sum_{z\in R}f(z)&\leq2\tau|R|-(\tau-1)(\ell+1)\leq\tau(s+\ell-2)-(\tau-1)(\ell+1)\\
&=\tau(s-3)+\ell+1<\tau(s-2),
\end{aligned}
\]
where the last step uses $\ell+1<2q'\leq2q\leq\tau$. This contradicts the lower bound, so at least $c+1$ classes have an arc to $R$.
\end{proof}

This completes the proof of Theorem~\ref{thm:general}.
\qed

\section{Ore-degree \texorpdfstring{$2k$}{2k} and connected graphs}\label{sec:question}

At Ore-degree $2k$, the star in Section~\ref{sec:intro} rules out a partition into independent pairs. We can still prescribe all the lists of Theorem~\ref{thm:main} if we allow the edges inside the classes to form a matching.
Indeed, suppose $\theta(G)\leq2k$ and let $M$ be a maximal matching. By maximality, each edge of $G-M$ has an end incident with an edge of $M$, so its degree sum decreases by at least one when we delete the edges of $M$. Thus $\theta(G-M)\leq2k-1$. We apply Theorem~\ref{thm:main} to $G-M$. In the resulting partition, each edge of $G$ inside a class belongs to $M$.

For proper colorings, Chen, Lih and Wu~\cite{CLW1994} conjectured that every connected graph of maximum degree $\Delta\geq1$ has an equitable $\Delta$-coloring apart from complete graphs, odd cycles and $K_{\Delta,\Delta}$ for odd $\Delta$.
Since $\theta(G)\leq2\Delta$, Theorem~\ref{thm:main} applies with $k=\Delta+1$. Can we take $k=\Delta$ with the same exceptions?

\begin{question}\label{que:clw}
Let $G$ be a connected graph on $n$ vertices with maximum degree $\Delta\geq1$.
Suppose that $G$ is neither a complete graph nor an odd cycle, and that $G\ne K_{\Delta,\Delta}$ when $\Delta$ is odd.
Write $n=\Delta s+m$ with $0\leq m<\Delta$.
Does $G$ have a $\bb$-coloring for every list $\bb$ of positive integers with sum $n$ in which every entry is at most $s+1$ and at most $m$ entries equal $s+1$?
\end{question}

For lists of length $\Delta$, Question~\ref{que:clw} is the Chen--Lih--Wu conjecture, since a list of length $\Delta$ with these restrictions has sum $\Delta s+m$ only when $m$ entries equal $s+1$ and all the others equal $s$. Kierstead and Kostochka~\cite{KK2008ore} proposed an Ore-type version of the Chen--Lih--Wu conjecture with further exceptional graphs.

Our induction does not carry over directly to Question~\ref{que:clw}. In Lemma~\ref{lem:setup}\ref{setup:recolor}, we recolor $F=G[B-y]$. Even when $G$ is connected, $F$ can be disconnected with a clique of order $\Delta(F)+1$ as a component, so $F$ need not satisfy the hypotheses of Question~\ref{que:clw}.

\bigskip
\noindent\textbf{Use of AI tools.}
The authors made extensive use of ChatGPT (OpenAI) and Claude (Anthropic) in developing the arguments and preparing the text and figures of this paper. The authors have verified all results and take full responsibility for the content of the paper.

\phantomsection

\end{document}